\documentclass[11pt,a4paper,reqno]{amsart}
\usepackage[T1]{fontenc}
\usepackage{lmodern}
\usepackage{amsmath,amssymb,mathtools,microtype}
\usepackage[margin=30mm,top=29mm,bottom=30mm,headheight=14pt]{geometry}
\usepackage{xcolor}
\definecolor{link}{RGB}{23,60,117}
\usepackage[colorlinks=true,linkcolor=link,citecolor=link,urlcolor=link,
  pdfauthor={Tommaso Sferruzza},
  pdftitle={Geometric formality of flag manifolds and Bott-Chern formality of C-spaces}]{hyperref}
\newtheorem{mainthm}{Theorem}

\newtheorem{thm}{Theorem}[section]
\newtheorem{prop}[thm]{Proposition}
\newtheorem{lem}[thm]{Lemma}
\newtheorem{cor}[thm]{Corollary}
\theoremstyle{definition}
\newtheorem{defn}[thm]{Definition}
\newtheorem{ex}[thm]{Example}
\newtheorem{rem}[thm]{Remark}
\numberwithin{equation}{section}
\newcommand{\R}{\mathbb R}
\newcommand{\C}{\mathbb C}
\newcommand{\Z}{\mathbb Z}
\newcommand{\CP}{\mathbb{CP}}

\newcommand{\A}{\mathcal A}
\newcommand{\HH}{\mathcal H}
\newcommand{\BC}{\mathrm{BC}}
\newcommand{\HA}{\mathrm{A}}
\newcommand{\HBC}{H_{\BC}}
\newcommand{\hBC}{\mathcal H_{\BC}}
\newcommand{\hA}{\mathcal H_{\HA}}
\newcommand{\db}{\bar\partial}
\newcommand{\ddb}{\partial\bar\partial}
\newcommand{\ddc}{\sqrt{-1}\,\partial\bar\partial}
\newcommand{\ii}{\sqrt{-1}}
\newcommand{\vol}{\mathrm{d}V}
\newcommand{\su}{\mathfrak{su}}
\newcommand{\g}{\mathfrak g}
\newcommand{\ta}{\mathfrak t}
\newcommand{\z}{\mathfrak z}
\newcommand{\alg}{\mathcal B}
\newcommand{\ealg}{\mathcal E}
\newcommand{\cO}{\mathcal O}
\DeclareMathOperator{\rk}{rk}
\DeclareMathOperator{\tr}{tr}
\DeclareMathOperator{\im}{im}
\DeclareMathOperator{\Span}{span}
\DeclareMathOperator{\Sym}{Sym}
\DeclareMathOperator{\SU}{SU}
\DeclareMathOperator{\Rea}{Re}
\DeclareMathOperator{\Ima}{Im}
\newcommand{\arxiv}[1]{\href{https://arxiv.org/abs/#1}{arXiv:#1}}

\begin{document}
\title[Geometric formality of flag manifolds and $C$-spaces]
{On geometric formality of flag manifolds and $C$-spaces}
\author{Tommaso Sferruzza}
\address{Instituto de Matem\'atica, Estat\'istica e Computa\c c\~ao Cient\'ifica,
Universidade Estadual de Campinas, Rua S\'ergio Buarque de Holanda, 651,
13083-859, Campinas, SP, Brasil}
\email{tommaso.sferruzza@gmail.com}
\date{}

\begin{abstract}
We prove that a generalized flag manifold admits a geometrically
formal Riemannian metric if and only if it is a product of irreducible
Hermitian symmetric spaces of compact type and copies of the
five-dimensional adjoint variety of type $G_2$. The same list
classifies the scalable flag manifolds and the flag manifolds which
are holomorphic images of compact geometrically Bott--Chern formal
manifolds. We then characterize the compact
$C$-spaces admitting a geometrically Bott--Chern formal metric in terms
of the base and the characteristic class of the Tits fibration.
On these spaces geometric Bott--Chern formality is equivalent to
ABC-geometric formality and implies the existence of a pluriclosed
metric.
\end{abstract}
\maketitle
\tableofcontents

\section{Introduction}

A Riemannian metric on a closed manifold is \emph{geometrically formal}
if the wedge product of any two harmonic forms is harmonic
\cite{Kot01}. On compact Riemannian symmetric spaces harmonic forms
are parallel. In particular, complex Grassmannians are geometrically
formal. For complete flags of simple groups of rank at least two,
Kotschick and Terzi\'c \cite{KT03} proved nonexistence of geometrically
formal metrics in the classical types and for $G_2/T^2$. Grama,
Negreiros and Oliveira \cite{GNO17} settled the remaining exceptional types.

In this paper we classify the generalized flag manifolds admitting
a geometrically formal metric. We then study the analogous problem
for geometric Bott--Chern formality on $C$-spaces. The two problems
are closely related, since the Tits fibration of a $C$-space is a
holomorphic principal torus bundle over a generalized flag manifold.

\subsection*{Geometric formality of flag manifolds}
Let us consider a generalized flag manifold $X=G^\C/P$, where $G^\C$
is a connected complex semisimple group and $P$ is a parabolic
subgroup. We denote by $Z=G_2^\C/P_2$ the five-dimensional adjoint
variety of type $G_2$, with the numbering of \cite{Bou02}.

\begin{mainthm}\label{targets}
For a generalized flag manifold $X$ of complex dimension $n$, the
following conditions are equivalent.
\begin{enumerate}
\item $X$ admits a geometrically formal Riemannian metric.
\item There is a graded real algebra homomorphism
$s:H^\bullet(X,\R)\to\A^\bullet(X,\R)$ such that $s(a)$ is a smooth
closed representative of $a$ for every $a\in H^\bullet(X,\R)$.
\item There exists an injective homomorphism of graded real algebras
\[
             H^\bullet(X,\R)\lhook\joinrel\longrightarrow
                         \bigwedge\nolimits^\bullet(\R^{2n})^* .
\]
\item $X$ is biholomorphic to a product of irreducible Hermitian
symmetric spaces of compact type and copies of $Z$.
\item $X$ admits a geometrically formal K\"ahler metric.
\end{enumerate}
\end{mainthm}

Theorem~\ref{targets} also recovers the obstructions for partial flags
in \cite{KT09,GNO17}. On $Z$ every K\"ahler metric is geometrically
formal, since the powers of its K\"ahler form span the harmonic forms.

The proof of \textup{(iii)}$\Rightarrow$\textup{(iv)} relies on two
observations about derivations of the cohomology algebra. Given a
K\"ahler class $h$, the embedding in~\textup{(iii)} allows us to use
the Lefschetz lowering operator to construct a derivation $D$ with
any prescribed value of $D(h)$ in positive even degree
(Lemma~\ref{order}). For a flag manifold of a simple group, however,
$D(h)$ must be divisible by $h$ in low degrees (Lemma~\ref{coxder}).
Thus the powers of $h$ span the cohomology in these degrees.
Counting Schubert cells then gives the list in~\textup{(iv)}.

\subsection*{Multiplicative representatives and scalability}
Manin \cite[p.~3185]{Man19} asked which spaces admit a multiplicative
choice of representatives of their cohomology classes. Theorem~\ref{targets}
answers this question for smooth forms on generalized flag manifolds.
Berdnikov and Manin \cite[Theorem~A]{BM22} call a simply connected
closed formal manifold \emph{scalable} if such a choice is possible
in the algebra of Whitney flat forms. These forms need not be smooth.
On a scalable flag manifold the representatives can always be chosen
harmonic for a single K\"ahler metric.

\begin{cor}\label{scalable}
For a generalized flag manifold $X$ of complex dimension $n$ endowed
with an arbitrary Riemannian metric $g$, the following are equivalent.
\begin{enumerate}
\item $X$ admits a geometrically formal Riemannian metric.
\item $X$ is scalable.
\item There exists a $1$-Lipschitz map $f:\R^{2n}\to(X,g)$ of positive
asymptotic degree, i.e.,
\[
                \limsup_{R\to\infty}\frac{1}{R^{2n}}
                   \int_{B_R(0)} f^*\vol_g>0 .
\]
\end{enumerate}
\end{cor}
\begin{proof}
The Schubert cell decomposition shows that $X$ is simply connected.
Moreover, $X$ is compact K\"ahler, hence formal by \cite{DGMS75}.
By \cite[Theorem~A]{BM22}, (i) implies (ii). Conversely, as in
\cite[Theorem~C]{BGM24}, we can evaluate the Whitney flat
representatives of a homogeneous basis at a common point where all
their product identities hold and the representative of the top
class is nonzero. Indeed, the finitely many identities hold almost
everywhere and the top representative has nonzero integral.
By Poincar\'e duality this gives the graded embedding in
Theorem~\ref{targets}\textup{(iii)}, hence (i). The equivalence of
(ii) and (iii) follows from \cite[Theorem~$\mathrm{C}'$]{BGM24}.
\end{proof}

\subsection*{Holomorphic maps and Bott--Chern formality}
A Hermitian metric is \emph{geometrically Bott--Chern formal} if the
wedge product of any two Bott--Chern harmonic forms is Bott--Chern
harmonic \cite{AT15}. For a K\"ahler metric this is equivalent to
geometric formality in the Riemannian sense.

Let us consider a surjective holomorphic map $f:M\to X$ from a
compact geometrically Bott--Chern formal manifold onto a compact
K\"ahler manifold. The pullback in de Rham cohomology need not be
injective. For instance, the pullback of a K\"ahler form by the Hopf
fibration $S^1\times S^3\to\CP^1$ is exact. In Bott--Chern cohomology
we prove that $f^*$ is injective (Proposition~\ref{evaluation}).

The generalized flag manifolds which arise as such images are
precisely the products in Theorem~\ref{targets}\textup{(iv)}
(Corollary~\ref{flagimages}). For an arbitrary K\"ahler target we also bound the number of distinct
roots of its volume polynomial along a K\"ahler direction. For the
incidence varieties this gives a short proof of
\cite[Theorem~3.7]{GZ26} which applies even when $M$ lies outside
Fujiki's class $\mathcal C$.

\subsection*{Formality of $C$-spaces}
By a \emph{$C$-space} we mean a quotient $M=G/K$ of a compact
connected Lie group by a closed connected subgroup, endowed with a
$G$-invariant complex structure $J$. As in \cite{Lau26,LM26}, we
allow $\pi_1(M)$ to be infinite. In the Tits fibration
\begin{equation}\label{titsintro}
  T\lhook\joinrel\longrightarrow M\xrightarrow{\ \pi\ } B
\end{equation}
the fiber $T=V/\Gamma$ is a complex torus and $B$ is a generalized
flag manifold. We denote by $c(\pi)\in H^2(B,\Gamma)$ the
characteristic class of the bundle and set
\[
 W_\pi=\{\lambda_*c(\pi)\mid\lambda\in V^\vee\}
 \subseteq H^{1,1}(B,\C).
\]
We write $W_\pi\overline{W_\pi}=0$ if $u\wedge\bar v=0$ in
$H^{2,2}(B,\C)$ for all $u,v\in W_\pi$.

A Hermitian metric is \emph{ABC-geometrically formal} if the sum of
the spaces of Bott--Chern and Aeppli harmonic forms is closed under
$\partial$, $\db$ and wedge product \cite{MS24}. This condition is
strictly stronger than geometric Bott--Chern formality \cite{S26}.

\begin{mainthm}\label{main}
For a $C$-space $(M,J)$ with Tits fibration \eqref{titsintro}, the
following conditions are equivalent.
\begin{enumerate}
\item $M$ admits a geometrically Bott--Chern formal Hermitian metric.
\item $M$ admits an ABC-geometrically formal Hermitian metric.
\item $B$ is a product of irreducible Hermitian symmetric spaces
      of compact type and copies of $Z$, and $W_\pi\overline{W_\pi}=0$.
\end{enumerate}
If these conditions hold, there exists a $G$-invariant
ABC-geometrically formal metric whose fundamental form $\omega$
satisfies
\begin{equation}\label{GL}
  \ddb\omega^k=0,\qquad 1\leq k\leq\dim_\C M-1 .
\end{equation}
\end{mainthm}

In fact, a single metric can realize both Riemannian geometric
formality and ABC-geometric formality, while satisfying \eqref{GL}
(Corollary~\ref{simultaneous}).

The Guan--Li condition \eqref{GL} (cf.~\cite{GL10}) implies that
$\omega$ is pluriclosed. For non-K\"ahler $C$-spaces of complex dimension three,
the existence of a pluriclosed metric already implies~\textup{(i)}
(Theorem~\ref{threefold}). This fails in higher dimensions
(Example~\ref{triple}).

For any holomorphic principal torus bundle with real characteristic
classes of type $(1,1)$ over a compact K\"ahler manifold, geometric
Bott--Chern formality of the total space implies
$W_\pi\overline{W_\pi}=0$. The converse holds if the base admits a
geometrically formal K\"ahler metric
(Proposition~\ref{necessity} and Theorem~\ref{bundle}).

\subsection*{Compact Lie groups and Calabi--Eckmann manifolds}
We apply Theorem~\ref{main} to two families of $C$-spaces.
If $G$ is a compact connected Lie group with Lie algebra $\g$
and left-invariant complex structure $J$, its Tits fibration is the
projection $\pi:G\to G/T$ onto the full flag manifold associated
with a suitable maximal torus $T$.

\begin{mainthm}\label{lie}
The manifold $(G,J)$ admits a geometrically Bott--Chern formal metric
if and only if one of the following holds for some $k\geq0$.
\begin{enumerate}
\item $\g=\R^{2k}$.
\item $\g=\su(2)\oplus\R^{2k+1}$.
\item $\g=\su(2)\oplus\su(2)\oplus\R^{2k}$ and, denoting by $x_1,x_2$
the positive generators of the two factors of $\CP^1\times\CP^1$,
\[
                 W_\pi=\C(x_1+\ii t x_2),\qquad t\in\R\setminus\{0\}.
\]
\end{enumerate}
In each case there exists a left-invariant ABC-geometrically formal
metric satisfying \eqref{GL}.
\end{mainthm}

Finally, for the Calabi--Eckmann manifolds $M_{u,v}^\tau$ on
$S^{2u+1}\times S^{2v+1}$ (cf.~\cite[Section~9]{ST25}), the base
$\CP^u\times\CP^v$ always satisfies Theorem~\ref{targets}\textup{(iv)}.
Thus geometric Bott--Chern formality is equivalent to
$W_\pi\overline{W_\pi}=0$. This holds precisely when $u,v\leq1$ and,
if $u=v=1$, the period ratio $\tau$ of the elliptic fiber is purely
imaginary (Corollary~\ref{ce}). For $S^3\times S^3=\SU(2)\times\SU(2)$
this is precisely the condition in Theorem~\ref{lie}\textup{(iii)}.

All manifolds are assumed to be connected.

\section{Geometric formality of flag manifolds}\label{sec:flags}

We first study derivations of the even cohomology algebra of a
compact K\"ahler manifold. We then specialize to flag manifolds.

\subsection{The action of derivations on a K\"ahler class}\label{sec:derivations}
Let us consider a compact K\"ahler manifold $X$ of complex dimension
$n$ and a K\"ahler class $h$. We write
\[
          A^j=H^{2j}(X,\R),\qquad A=\bigoplus_{j=0}^n A^j .
\]
With this grading, multiplication by $h$ has degree one. Throughout
this section a derivation satisfies $D(ab)=D(a)b+aD(b)$, since the
original cohomological degrees are even. We ask
which classes can occur as $D(h)$ when $D$ is a derivation of $A$.
The following lemma shows that under the embedding assumption we
can prescribe $D(h)$ arbitrarily in every positive degree.

\begin{lem}\label{order}
If $U$ is a finite-dimensional real vector space and there is an
algebra embedding $A\hookrightarrow\bigwedge^\bullet U^*$ taking
$A^j$ to $\bigwedge^{2j} U^*$, then for every $a\in A^d$, $d\geq1$,
there is a derivation $D$ of degree $d-1$ on $A$ such that $D(h)=a$.
\end{lem}
\begin{proof}
We identify $A$ with its image. Since $h^n\ne0$, we may restrict
to a real $2n$-plane in $U$ on which $h^n$ is nonzero. The restriction
is injective in top degree and hence in every degree by Poincar\'e
duality. Thus $h$ is a symplectic form on this plane.

In a symplectic basis $e_1,f_1,\ldots,e_n,f_n$, the Lefschetz lowering
operator on forms is $\Lambda=\sum_i\iota_{f_i}\iota_{e_i}$.
It preserves $A$. Indeed, a primitive class $b\in A^k$ satisfies
$h^{n-2k+1}b=0$, so it is primitive also as a form on the plane and $\Lambda b=0$.
By the Lefschetz decomposition such classes and their multiples by
powers of $h$ span $A$, and the linear Lefschetz identities give
\begin{equation}\label{lefoperator}
 \Lambda(h^j b)=j(n-2k-j+1)h^{j-1}b,\qquad 1\leq j\leq n-2k .
\end{equation}

The failure of $\Lambda$ to satisfy the Leibniz rule gives the
derivation we need. Indeed, for fixed $a\in A^d$ we have
\begin{align*}
 D_a(b)&=\Lambda(ab)-(\Lambda a)b-a\Lambda b\\
       &=\sum_i\big(\iota_{f_i}a\wedge\iota_{e_i}b
                    -\iota_{e_i}a\wedge\iota_{f_i}b\big).
\end{align*}
The second line satisfies the Leibniz rule in $b$, since all elements
of $A$ have even cohomological degree. If $L$ denotes multiplication
by $h$, then $[\Lambda,L]a=(n-2d)a$ and $\Lambda h=n$. Hence
\[
                D_a(h)=[\Lambda,L]a-a\Lambda h=-2d\,a .
\]
The derivation $D=-D_a/(2d)$ has the desired property.
\end{proof}

\subsection{Derivations on flag manifolds}\label{sec:weyl}
We now consider a flag manifold $X=G^\C/P$ of complex dimension
$n>0$, where $G^\C$ is simple of rank $\ell\geq2$. We denote by
$W$ its Weyl group, by $W_P$ the Weyl group of a Levi factor of $P$
and by $S$ the polynomial algebra on the complexified reflection
representation of $W$. Both $R=S^{W_P}$ and $S^W$ are polynomial
algebras \cite{Hum90}, graded by polynomial degree in $S$. We choose
homogeneous basic invariants so that
\[
 S^W=\C[f_1,\ldots,f_\ell],\qquad
 2=d_1<d_2\leq\cdots\leq d_\ell,\qquad d_i=\deg f_i .
\]
Set $q=d_\ell-d_{\ell-1}$. We denote by $E$ the Euler derivation,
given by $E(b)=j b$ for $b\in A^j$, and set $A^s=0$ for $s<0$.

\begin{lem}\label{coxder}
Every homogeneous derivation $D$ of $A$ of degree $s<q$ is a multiple
of the Euler derivation. More precisely, there exists $c\in A^s$ such that
\begin{equation}\label{radial}
                        D(b)=j\,c\,b,\qquad b\in A^j .
\end{equation}
\end{lem}
\begin{proof}
We extend $D$ by complex linearity. Set $I=(f_1,\ldots,f_\ell)R$.
By Borel's presentation \cite{Bor53},
\[
             A_\C=H^{2\bullet}(X,\C)\simeq (S/IS)^{W_P}\simeq R/I .
\]
Indeed, averaging over $W_P$ gives invariant representatives and,
by averaging the coefficients of the $f_i$, we get $IS\cap R=I$.
We replace the last equation $f_\ell=0$ by $f_\ell=1$. The resulting
algebra consists of functions on a finite set, so all its derivations
vanish. We use this to prove \eqref{radial}.

\smallskip
\noindent\emph{The finite set.}
Let us consider
\[
          Q=R/(f_1,\ldots,f_{\ell-1},f_\ell-1),\qquad N=[W:W_P].
\]
By \cite[Section~4, in particular the proof of Corollary~4.4]{Spr74},
a Coxeter element $w$ of order $d_\ell$ has a regular eigenvector $v$.
Since the stabilizer of $v$ is trivial, its eigenvalue $\zeta$ has
order $d_\ell$. For $i<\ell$ we have
$f_i(v)=f_i(wv)=\zeta^{d_i}f_i(v)$, so $f_i(v)=0$. Since the
invariants separate $W$-orbits and $v\ne0$, we may rescale $v$ so
that $f_\ell(v)=1$. Thus $Wv$ consists of $N$ distinct $W_P$-orbits.
Evaluation on these orbits gives a surjection $Q\to\C^N$, since we
can interpolate on $Wv$ and average over $W_P$.

\smallskip
\noindent\emph{Passing back to cohomology.}
By the Schubert cell decomposition $\dim_\C A_\C=N$. If
$u_1,\ldots,u_N\in R$ represent a homogeneous basis and are themselves
homogeneous, every homogeneous polynomial $p\in R$ of degree $m$
can be written as
\[
 p=\sum_{\deg u_k=m} c_k u_k+\sum_{i=1}^{\ell} f_i p_i,\qquad
                        \deg p_i=m-d_i
\]
with zero terms omitted. In $Q$ the second sum reduces to $p_\ell$,
of strictly lower degree. Induction on $m$ therefore gives
\[
 [p]_Q=\sum_{\deg u_k=m} c_k [u_k]_Q
                +\sum_{\deg u_k<m} c'_k [u_k]_Q .
\]
In particular, the $[u_k]_Q$ span $Q$. Since $Q$ surjects onto
$\C^N$, they form a basis and $Q\simeq\C^N$. If $[p]_Q=0$, the
coefficients $c_k$ with $\deg u_k=m$ must vanish. These are precisely
the coordinates of $[p]_{A_\C}$. Thus a \emph{homogeneous} polynomial
vanishing in $Q$ also vanishes in $A_\C$.

\smallskip
\noindent\emph{The derivation.}
Since $R$ is a polynomial algebra, we can lift $D$ to a homogeneous
derivation $\widetilde D$ of $R$. We fix homogeneous polynomial generators of $R$ and for
each such $z$ choose a homogeneous lift of $D([z]_{A_\C})$ as
$\widetilde D(z)$. Then $\widetilde D$ induces
$D$ modulo $I$, so $\widetilde D(I)\subseteq I$. For $i<\ell$ we have
\[
 \widetilde D(f_i)\in(f_1,\ldots,f_\ell),\qquad
 d_i+\deg D\leq d_{\ell-1}+\deg D<d_\ell .
\]
Thus $\widetilde D(f_i)$ already belongs to
$I_0=(f_1,\ldots,f_{\ell-1})R$. Since $\widetilde D(f_\ell)\in I$ is
homogeneous of degree $d_\ell+s$, we may write
\[
           \widetilde D(f_\ell)=d_\ell\,u f_\ell+r,\qquad
                   r\in I_0 ,
\]
with $u$ homogeneous of degree $s$ (zero if $s<0$). We also write $E$ for the Euler derivation
of $R$. Then $\delta=\widetilde D-uE$ is homogeneous of degree $s$
and sends every $f_i$ into $I_0$, including $f_\ell$. In particular,
$\delta$ preserves the ideal $(I_0,f_\ell-1)$ and induces a derivation
of $Q\simeq\C^N$. This derivation is zero since it kills the
coordinate idempotents.

Thus for every homogeneous $p\in R$, the polynomial $\delta(p)$
vanishes in $Q$. It is homogeneous, so it also vanishes in $A_\C$
by the preceding argument. Hence $D=[u]_{A_\C}E$ on $A_\C$.
Taking real parts on $A$ proves \eqref{radial}.
\end{proof}

\begin{prop}\label{primitiveobstruction}
For $X=G^\C/P$ with $G^\C$ simple of rank $\ell\geq2$, if
$H^\bullet(X,\R)$ embeds as a graded algebra into an exterior
algebra, then for every K\"ahler class $h$ we have
\[
 H^{2d}(X,\R)=\R h^d,\qquad 1\leq d\leq\min\{q,n\}.
\]
\end{prop}
\begin{proof}
For $a\in A^d$ in the stated range, Lemma~\ref{order} gives a
derivation $D$ of degree $d-1$ with $D(h)=a$. Since $d-1<q$,
Lemma~\ref{coxder} gives $a=D(h)=ch$ for some $c\in A^{d-1}$.
Thus $A^d=hA^{d-1}$, and the result follows by induction from $A^0=\R$.
\end{proof}

For complete flags, Lemma~\ref{coxder} can also be deduced from
Briggs' formula for the Hilbert series of the derivations of the
coinvariant algebra \cite[Theorem~4]{Bri20}.
Indeed, the codegrees are $d_\ell-d_i$, so the two smallest are $0$
and $q$. Up to degree $q-1$ his series therefore agrees with the
Hilbert series of $A_\C$. For $s<q$ the map
\[
 A_\C^s\longrightarrow\operatorname{Der}^s(A_\C),\qquad c\longmapsto cE
\]
is injective. Indeed, if $cE=0$, then $c$ annihilates every class of
positive degree. Since $s<q\leq n=\sum_i(d_i-1)$, Poincar\'e duality
gives $c=0$. Equality of dimensions gives surjectivity.
For partial flags we work directly with the $W_P$-invariant
subalgebra of the coinvariant algebra, so we need no extension of
its derivations to the full coinvariant algebra.

\subsection{The list of flag manifolds}
Under the assumptions of Proposition~\ref{primitiveobstruction},
$b_{2d}=1$ for $1\leq d\leq\min\{q,n\}$. Thus there is exactly one
Schubert cell in each of these complex dimensions. The degrees of
the basic invariants in \cite{Bou02,Hum90} give the following values
of $q$.
\[
\begin{array}{c|ccccc}
 \text{Type}& A_\ell & B_\ell,C_\ell,D_\ell & E_6 & G_2,F_4,E_7 & E_8\\ \hline
 q&1&2&3&4&6
\end{array}
\]

\begin{proof}[Proof of Theorem~\ref{targets}]
The assertion is clear for a point. We may thus assume that $n>0$.
If a Riemannian metric on $X$ is geometrically formal, the map $s$
assigning to each cohomology class its harmonic representative
satisfies~\textup{(ii)}.

For any map $s$ as in \textup{(ii)} we have
\[
  s(ab)=s(a)\wedge s(b),\qquad d(s(a))=0,\qquad [s(a)]=a.
\]
The last identity gives injectivity. Since the differential on
cohomology is zero, $s$ is an embedding of differential graded algebras. If $\mu$ generates $H^{2n}(X,\R)$,
there exists $x\in X$ with $s(\mu)_x\ne0$. Evaluation at $x$ gives
\[
 H^\bullet(X,\R)\longrightarrow\bigwedge\nolimits^\bullet T_x^*X,
 \qquad a\longmapsto s(a)_x .
\]
This map is injective in top degree, hence in every degree by
Poincar\'e duality. Identifying $T_xX$ with $\R^{2n}$ gives
\textup{(iii)}.

We now prove \textup{(iii)}$\Rightarrow$\textup{(iv)}. Each simple factor of a product
has its cohomology algebra embedded in that of the product by
pullback. We may therefore assume that $G^\C$ is simple. In rank one
$X=\CP^1$. For $\ell\geq2$, the Schubert cell decomposition gives
\[
 b_{2d}(X)=\#\{\text{minimal representatives of length }d
                    \text{ in } W/W_P\},
\]
where $W_P$ is the Weyl group of a Levi factor of $P$. Since $b_2=1$
by Proposition~\ref{primitiveobstruction},
exactly one simple reflection $s_i$ lies outside $W_P$. Thus $P$ is
the maximal parabolic $P_i$. We use the numbering of \cite{Bou02}.

In type $A_\ell$ all these quotients are Grassmannians. In every other
type $q\geq2$, so there can be at most one cell of complex dimension
two. Each neighbor $j$ of $i$ gives such a cell, corresponding to
$s_js_i$. Hence $i$ is an end vertex.

More generally, a simple path $i=i_1,i_2,\ldots,i_d$ in the Dynkin
diagram gives a minimal representative
\[
                         s_{i_d}\cdots s_{i_2}s_i .
\]
Indeed, no cancellation or braid move is possible. By the word
property \cite[Theorem~3.3.1]{BB05}, this is the unique reduced
expression of the element. In particular, right multiplication
by any $s_j$ with $j\ne i$ increases the length, which gives minimality
in the coset. Distinct paths therefore give
distinct Schubert cells.

For $E_\ell$, $\ell=6,7,8$, we consider the first $\ell$ vertices
of the following diagram.
\[
\setlength{\unitlength}{1pt}
\begin{picture}(202,46)(-5,-14)
 \thinlines
 \multiput(3,0)(32,0){6}{\line(1,0){26}}
 \put(64,3){\line(0,1){20}}
 \multiput(0,0)(32,0){7}{\circle{6}}
 \put(64,26){\circle{6}}
 \put(0,-10){\makebox(0,0){\small$1$}}
 \put(75,26){\makebox(0,0){\small$2$}}
 \put(32,-10){\makebox(0,0){\small$3$}}
 \put(64,-10){\makebox(0,0){\small$4$}}
 \put(96,-10){\makebox(0,0){\small$5$}}
 \put(128,-10){\makebox(0,0){\small$6$}}
 \put(160,-10){\makebox(0,0){\small$7$}}
 \put(192,-10){\makebox(0,0){\small$8$}}
\end{picture}
\]
If $i$ is at distance $r$ from vertex $4$, the path from $i$ to $4$
can be continued in two ways. This gives two cells of complex
dimension $r+2$, so $r+2>q$. For instance, starting at $i=2$ we
obtain the paths $(2,4,3)$ and $(2,4,5)$, whereas $b_6$ must be one.
The inequality leaves vertices $1,6$ of $E_6$, vertex $7$ of $E_7$
and none of $E_8$.

In type $F_4$, starting at vertex $1$ we have the two sequences
\[
                        (1,2,3,4),\qquad (1,2,3,2).
\]
The second one also gives a unique reduced expression, since the
braid relation between $s_2$ and $s_3$ has length four. Reversing
the numbering gives the same conclusion at the other end. Thus
$b_8(X)\geq2$ at either end, whereas $q=4$.

The remaining vertices of $E_6$ and $E_7$ are cominuscule, so their
quotients are Hermitian symmetric.
For the classical groups, the first vertex of $B_\ell,C_\ell,D_\ell$
gives a quadric, a projective space and a quadric, respectively.
The last vertex of $C_\ell$ gives the Lagrangian Grassmannian and the
two spin vertices of $D_\ell$ give the spinor varieties. The last
vertex of $B_\ell$ also gives a spinor variety. Indeed, intersecting
a maximal isotropic subspace of $\C^{2\ell+2}$ with a fixed
nondegenerate hyperplane identifies either component of the even
orthogonal Grassmannian with the odd one. Conversely, for a maximal
isotropic $\ell$-plane $U$ in the hyperplane, the two isotropic
lines in $U^\perp/U$ in the ambient space give its two extensions,
one in each component.
All these spaces are
Hermitian symmetric.

Finally, in type $G_2$ the Weyl group is dihedral of order twelve.
For either maximal parabolic there is one minimal representative
of each length from zero to five, given in positive length by the
alternating word ending in $s_i$. Thus $b_{2d}=1$ for $0\leq d\leq5$.
The closed orbit $G_2^\C/P_1$ in the projectivization of the
seven-dimensional representation lies on the invariant smooth quadric
and has the same dimension, hence is the quadric itself. The other
quotient is $Z=G_2^\C/P_2$. This proves \textup{(iv)}.

For \textup{(iv)}$\Rightarrow$\textup{(v)} we take the symmetric
metric on each Hermitian symmetric factor and any K\"ahler metric
on $Z$. In the first case harmonic forms are parallel. In the second
case they are spanned by the powers of the K\"ahler form. The product
metric is therefore geometrically formal. Finally, \textup{(v)}
implies \textup{(i)}.
\end{proof}

The argument for \textup{(i)}$\Rightarrow$\textup{(iii)} applies to
any closed oriented manifold. Thus if $X$ is excluded by
Theorem~\ref{targets}\textup{(iv)}, no closed oriented manifold with
the same real cohomology algebra as $X$ admits a geometrically formal
metric.

\begin{ex}\label{seven}
For the isotropic Grassmannians $B_3/P_2$ and $C_3/P_2$ one can
see the obstruction directly from Lemma~\ref{order}. Both have
complex dimension seven and $b_2=1$, $b_4=b_6=b_8=2$. Indeed, the
minimal representatives of length two are $s_1s_2,s_3s_2$ and those
of length three are $s_1s_3s_2,s_2s_3s_2$.
For a nonzero real primitive class $a\in H^4$ we can write
\[
                   a^2=u h^4+v h^2a,\qquad u>0 ,
\]
where the positivity follows from the Hodge--Riemann bilinear
relations after multiplication by $h^3$. If the embedding existed,
we would have $D_a(a)=\Lambda(a^2)$ since $\Lambda a=0$.
The Leibniz rule for $D_a$ in Lemma~\ref{order} would then give
\[
 \Lambda(a^{k+1})=a\Lambda(a^k)+k a^{k-1}\Lambda(a^2),
\]
and hence $\Lambda(a^4)=6a^2\Lambda(a^2)$. The left-hand side vanishes by
degree. On the other hand, $\Lambda(a^2)=16u h^3+4v h a$
by \eqref{lefoperator}. Since $h^4a=0$, we obtain
\[
            a^2\Lambda(a^2)=4u(4u+v^2)h^7\ne0 .
\]
\end{ex}

\section{Bott--Chern and Aeppli harmonic forms}\label{sec:prelim}

Let us consider a compact complex manifold $M=(M,J)$ of complex
dimension $n$.
We denote by $\A^{p,q}(M)$ the space of smooth complex-valued forms
of type $(p,q)$ and by $\A^{\bullet,\bullet}(M)$ the corresponding
double complex. The Bott--Chern and Aeppli cohomologies
are defined, respectively, by
\[
 \HBC^{p,q}(M)=
 \frac{\ker\partial\cap\ker\db}{\im\ddb},\qquad
 H_{\HA}^{p,q}(M)=
 \frac{\ker\ddb}{\im\partial+\im\db},
\]
where the quotients are taken in bidegree $(p,q)$. The first is a
bigraded algebra and the second is a bigraded module over it. We write
$\HBC^{p,p}(M,\R)$ for the classes fixed by complex conjugation.

For a Hermitian metric $g$ on $M$ we write $\omega=g(J\cdot,\cdot)$
and $\vol_g=\omega^n/n!$. We extend the Hodge star complex linearly. By
the Hodge theory of the Bott--Chern and Aeppli Laplacians \cite{Sch07},
each class admits a unique harmonic representative. Omitting the
bidegree, the harmonic spaces are
\begin{align*}
 \hBC(M,g)&=\ker\partial\cap\ker\db\cap\ker(\ddb)^*,\\
 \hA(M,g)&=\ker\partial^*\cap\ker\db^*\cap\ker\ddb.
\end{align*}
In particular, $*_{g}$ maps $\hBC^{p,q}(M,g)$ isomorphically onto
$\hA^{n-q,n-p}(M,g)$. We denote by $H_g$ the map associating to a
Bott--Chern class its harmonic representative. It commutes with complex
conjugation. In top bidegree one has
\begin{equation}\label{top}
                     \hBC^{n,n}(M,g)=\C\,\vol_g .
\end{equation}
Indeed, $f\vol_g$ is Bott--Chern harmonic if and only if $\ddb f=0$,
which forces $f$ to be constant by compactness.

\begin{defn}[\cite{AT15,MS24}]\label{def:formality}
A Hermitian metric $g$ on $M$ is called
\begin{enumerate}
\item \emph{geometrically Bott--Chern formal} if $\hBC(M,g)$ is
closed under wedge product,
\item \emph{ABC-geometrically formal} if $\hBC(M,g)+\hA(M,g)$ is
closed under $\partial$, $\db$ and wedge product.
\end{enumerate}
We say that $M$ is geometrically Bott--Chern formal, respectively
ABC-geometrically formal, if it admits such a metric.
\end{defn}

The first condition amounts to the multiplicativity of $H_g$.
The second implies the first. Indeed, every $d$-closed form of pure
type in $\hBC(M,g)+\hA(M,g)$ is Bott--Chern harmonic, since
$(\ddb)^*$ vanishes on both summands. We shall use the following
characterization of the second condition.

\begin{lem}[{\cite[Definition~4.5]{MS24}}]\label{criterion}
A Hermitian metric $g$ is ABC-geometrically formal if and only if there
exists a bigraded subalgebra $\alg\subseteq\A^{\bullet,\bullet}(M)$
with the following properties.
\begin{enumerate}
\item $\alg$ is preserved by $\partial,\db$ and $*_g$, and $\ddb\alg=0$.
\item The inclusion of $\alg$ induces isomorphisms in Bott--Chern and
Aeppli cohomology.
\end{enumerate}
In this case $\alg=\hBC(M,g)+\hA(M,g)$ and
$\hBC(M,g)=\alg\cap\ker\partial\cap\ker\db$.
\end{lem}

For the algebras used below one can see the last two equalities directly.
Indeed, a $d$-closed element of pure type in $\alg$ is Bott--Chern harmonic by~(i),
and~(ii) gives all the harmonic representatives. By Hodge duality,
$\hA(M,g)\subseteq\alg$. If $u\in\alg^{p,q}$ and $u_{\HA}$ is the
Aeppli harmonic representative of its class, then
$u-u_{\HA}\in\partial\alg+\db\alg$ by~(ii). This difference is
$d$-closed by~(i), hence Bott--Chern harmonic.

\begin{rem}\label{remark:omega}
If $\omega\in\alg$ in Lemma~\ref{criterion}, then $g$ satisfies
\eqref{GL}, since $\omega^k\in\alg$ for every $k$. The inclusion of the
fundamental form will follow from the choice of metric in our construction.
\end{rem}

On a compact K\"ahler manifold we identify $\HBC^{p,q}$ with the
$(p,q)$-summand $H^{p,q}$ of the complex de Rham cohomology. If the
metric is itself K\"ahler, the Bott--Chern, Aeppli and de Rham harmonic
spaces of pure type agree. We use $H^{1,1}(M,\R)$ for the real subspace
of $H^{1,1}(M)$.

\section{Holomorphic maps onto K\"ahler manifolds}\label{sec:target}

\subsection{Evaluation of harmonic representatives}
A first consequence of geometric Bott--Chern formality is that the
nilpotency order of a semipositive form of constant rank can be read
off from its Bott--Chern class.

\begin{prop}\label{rank}
On a compact geometrically Bott--Chern formal manifold $(M,g)$, every
real $d$-closed semipositive $(1,1)$-form $\beta$ of constant complex
rank $r$ satisfies
\[
 [\beta]^k_{\BC}\ne0\quad\text{for }0\leq k\leq r,\qquad
 [\beta]_{\BC}^{r+1}=0 .
\]
\end{prop}
\begin{proof}
We write $\alpha=H_g([\beta]_{\BC})=\beta+\ddc u$ for a real smooth
function $u$. At a minimum point $x$ of $u$ one has
$\alpha_x\geq\beta_x\geq0$. Hence $\alpha_x^k\ne0$ for $k\leq r$.
Since $\alpha^k=H_g([\beta]_{\BC}^k)$, the corresponding classes are
nonzero. The last equality follows from $\beta^{r+1}=0$.
\end{proof}

For a holomorphic submersion, every minimum of $u$ is a regular
point and $f^*\omega_B+\ddc u\geq f^*\omega_B$ there. This suffices
for the Tits fibration and hence for the proof of Theorem~\ref{main}.
For maps with critical points we use the following lemma of
Guo and Zheng.

\begin{lem}[{\cite[Lemma~3.3]{GZ26}}]\label{GZlemma}
For a surjective holomorphic map $f:M\to B$ between compact complex
manifolds, a K\"ahler form $\omega_B$ on $B$ and a function
$u\in C^\infty(M,\R)$, there exists a regular point $x$ of $f$ such that
\[
                 (f^*\omega_B+\ddc u)_x\ \geq\ \tfrac12(f^*\omega_B)_x .
\]
\end{lem}

\begin{prop}\label{evaluation}
If $f:M\to B$ is a surjective holomorphic map from a compact
geometrically Bott--Chern formal Hermitian manifold $(M,g)$ onto a
compact K\"ahler manifold $B$ of complex dimension $n_B>0$, then
$f^*$ is injective in Bott--Chern cohomology. Moreover, for every
K\"ahler class $b$ on $B$ there exist a regular point $x$ of $f$ and
a complex subspace $U_x\subset T_xM$ with
$T_xM=\ker d f_x\oplus U_x$ such that
\begin{equation}\label{evaluationmap}
 \Phi:H^\bullet(B,\C)\longrightarrow
        \bigwedge\nolimits^\bullet U_{x,\R}^*\otimes\C,\qquad
 c\longmapsto H_g(f^*c)_x|_{U_x}
\end{equation}
is an injective homomorphism of bigraded algebras and $\Phi(b)$ is
positive definite. Here $U_{x,\R}$ is the underlying real vector
space of $U_x$, of dimension $2n_B$.
\end{prop}

\begin{proof}
For a K\"ahler form $\omega_B$ in $b$ we can write
$H_g(f^*b)=f^*\omega_B+\ddc u$. We choose a point $x$ as in
Lemma~\ref{GZlemma} and a complex complement $U_x$ of $\ker d f_x$.
Since $d f_x$ maps $U_x$ isomorphically onto $T_{f(x)}B$,
the restriction of $f^*\omega_B$ to $U_x$ is positive definite.
The same holds for $\Phi(b)$ by Lemma~\ref{GZlemma}. In
\eqref{evaluationmap} the pullback is taken in Bott--Chern
cohomology, using the $\ddb$-lemma on $B$. Thus $\Phi$ preserves
bidegrees, commutes with conjugation and is multiplicative. Since
$\Phi(b^{n_B})=\Phi(b)^{n_B}\ne0$, its restriction to $H^{2n_B}(B,\C)$ is
injective. Poincar\'e duality on $B$ gives injectivity in every
degree, and hence also the injectivity of $f^*$.
\end{proof}

\begin{cor}\label{flagimages}
A generalized flag manifold $X$ is the image of a compact
geometrically Bott--Chern formal manifold under a surjective
holomorphic map if and only if $X$ is a product of irreducible
Hermitian symmetric spaces of compact type and copies of $Z$.
\end{cor}
\begin{proof}
For $\dim_\C X>0$, restriction of \eqref{evaluationmap} to real
cohomology gives the embedding in
Theorem~\ref{targets}\textup{(iii)}, since $\Phi$ commutes with
complex conjugation. Conversely, every product in the statement admits
a geometrically formal K\"ahler metric by Theorem~\ref{targets}.
This metric is geometrically Bott--Chern formal by the K\"ahler
identities, so the identity map suffices. This also covers the case
of a point.
\end{proof}

\subsection{The volume polynomial}
We now return to the setting of Proposition~\ref{evaluation}.
Set $\omega_{U_x}=\Phi(b)$. We denote by $L$ exterior multiplication by
$\omega_{U_x}$ and by $\Lambda$ its adjoint with respect to the Hermitian
product on $U_x$ defined by $\omega_{U_x}$.

\begin{lem}\label{lowering}
The algebra $\ealg=\im\Phi$ is preserved by $\Lambda$. The real vector
space
\[
 \mathcal S=\{A\in\operatorname{End}_{\C}(U_x)\mid A=A^*,\
       \eta_A:=\omega_{U_x}(A\cdot,\cdot)\in\ealg^{1,1}\}
\]
contains the identity and is closed under the Jordan product
$A\circ D=(AD+DA)/2$.
\end{lem}
\begin{proof}
If $c\in H^k(B,\C)$ is primitive with respect to $b$ and $k\leq n_B$,
then
\[
                 L^{n_B-k+1}\Phi(c)=\Phi(b^{n_B-k+1}c)=0.
\]
Thus $\Phi(c)$ is primitive on $U_x$. By the Lefschetz decomposition
on $B$, the elements $L^j\Phi(c)$, with $c$ primitive, span $\ealg$.
The linear Lefschetz identities yield
\[
 \Lambda L^j\Phi(c)=j(n_B-k-j+1)L^{j-1}\Phi(c),\qquad j\geq1,
\]
and $\Lambda\Phi(c)=0$. This proves the first assertion.

Clearly $I\in\mathcal S$. For any $A\in\mathcal S$, diagonalizing $A$
in a unitary frame gives
\begin{equation}\label{squares}
        2\eta_{A^2}=2\tr_{\C}(A)\eta_A-\Lambda(\eta_A\wedge\eta_A).
\end{equation}
Indeed, if $\eta_A=\sum_j\lambda_j e_j$ and $\omega_{U_x}=\sum_j e_j$ in
this frame, the coefficient of $e_j$ in $\Lambda(\eta_A^2)$ is
$2\lambda_j\sum_{k\ne j}\lambda_k$. It follows that
$A^2\in\mathcal S$. Polarizing proves the claim.
\end{proof}

\begin{prop}\label{volpoly}
Under the assumptions of Proposition~\ref{evaluation}, for every
$a\in H^{1,1}(B,\R)$ and every K\"ahler class $b$ the polynomial
\[
                            \int_B(a+tb)^{n_B}
\]
has only real roots and at most $h^{1,1}(B)$ distinct roots.
\end{prop}
\begin{proof}
For $a\in H^{1,1}(B,\R)$ we denote by $A\in\mathcal S$ the endomorphism
defined by $\Phi(a)=\eta_A$. Comparing the top-degree classes $(a+tb)^{n_B}$ and
$b^{n_B}$ and evaluating by means of $\Phi$, we get
\begin{equation}\label{det}
 \frac{\displaystyle\int_B(a+tb)^{n_B}}{\displaystyle\int_B b^{n_B}}
      =\frac{(\eta_A+t\omega_{U_x})^{n_B}}{\omega_{U_x}^{n_B}}
      =\det\nolimits_{\C}(A+tI).
\end{equation}
The roots are real since $A$ is Hermitian. If
$\lambda_1,\ldots,\lambda_s$ are its distinct eigenvalues, the
orthogonal projections
\[
                 P_i=\prod_{j\ne i}
                 \frac{A-\lambda_j I}{\lambda_i-\lambda_j}
\]
belong to $\mathcal S$ by Lemma~\ref{lowering}, since $\mathcal S$
contains all polynomials in $A$ with real coefficients. These $s$
projections are linearly independent. Finally, $\Phi$ is injective and
commutes with conjugation, whence
$\dim_\R\mathcal S=h^{1,1}(B)$. This gives the bound.
\end{proof}

\begin{rem}
For a geometrically formal K\"ahler metric the Jordan product on
harmonic $(1,1)$-forms was considered by Nagy \cite{Nag06}, see also
\cite{GN09}. In our setting the adjoint $\Lambda$ in \eqref{squares}
is defined by the restriction of $H_g(f^*b)$ to $U_x$. In particular, we
do not require the adjoint of exterior multiplication by the fundamental
form of $g$ to preserve Bott--Chern harmonic forms.
\end{rem}

\begin{ex}\label{flag3}
For $r\geq2$, let us consider the incidence variety
\[
   I_r=\{(\ell,H)\in\CP^r\times(\CP^r)^\vee\mid \ell\subset H\}.
\]
We denote by $x,y$ the restrictions of the two hyperplane classes.
The first projection realizes $I_r$ as a $\CP^{r-1}$-bundle over
$\CP^r$, so $h^{1,1}(I_r)=2$. Since $I_r$ is a divisor of bidegree
$(1,1)$, integration on the ambient product gives
\[
          \int_{I_r}(ux+vy)^{2r-1}
            =\binom{2r-1}{r}u^{r-1}v^{r-1}(u+v).
\]
For $a=x$ and $b=x+y$ the roots are $0,-1,-1/2$. Proposition~\ref{volpoly}
thus excludes $I_r$ as a target, extending \cite[Theorem~3.7]{GZ26}
beyond Fujiki's class $\mathcal C$. For the Riemannian obstruction
we refer to \cite[Theorem~1]{KT09} and, for the $S^2$-bundle
$I_2=\SU(3)/T^2\to\CP^2$, to \cite[Theorem~25]{KT11}.
\end{ex}

\subsection{Descent to the base}
The evaluation in Proposition~\ref{evaluation} takes place at a single
point. For submersions, an additional hypothesis allows us to recover
a metric on the base.

\begin{prop}\label{descent}
Let us consider a holomorphic submersion $f:M\to B$ with connected
fibers between compact complex manifolds of complex dimensions $n$
and $n_B$, respectively, where $B$ is K\"ahler.
If $M$ admits a geometrically Bott--Chern formal metric $g$ and a
$d$-closed $(n-n_B,n-n_B)$-form $\nu$ such that
$\int_{f^{-1}(y)}\nu\ne0$ for some $y\in B$, then each K\"ahler class
$b$ on $B$ contains a geometrically formal K\"ahler form $\omega_b$
such that
\[
                        f^*\omega_b=H_g(f^*b).
\]
\end{prop}
\begin{proof}
We may assume $n_B>0$. We fix a K\"ahler form $\omega_0$ in $b$ and set
$\alpha=H_g(f^*b)$, $\gamma=H_g([\nu]_{\BC})$. Since $f_*\nu$ is a
nonzero constant, we have
\[
        \int_M\alpha^{n_B}\wedge\gamma=(f_*\nu)\int_B\omega_0^{n_B}\ne0 .
\]
By \eqref{top}, $\alpha^{n_B}\wedge\gamma$ is nowhere vanishing. Moreover,
$\alpha^{n_B+1}=0$ by multiplicativity. Thus $\alpha$ has constant rank
$n_B$. Writing $\alpha=f^*\omega_0+\ddc u$ and evaluating at a minimum of
$u$ shows that $\alpha$ is semipositive at one point. Its inertia is
constant, so $\alpha\geq0$ on $M$. The restriction of $u$ to each
fiber is plurisubharmonic, hence constant. It follows that
$u=f^*v$ for some smooth real function $v$ and
$\alpha=f^*(\omega_0+\ddc v)$. The form $\omega_b=\omega_0+\ddc v$ is
K\"ahler by the rank of $\alpha$.

We claim that $H_g(f^*c)$ descends to $B$ for every class $c$ on $B$.
By the Lefschetz decomposition and multiplicativity it suffices to
consider a primitive class $c$ of pure type and degree $k\leq n_B$
with respect to $b$. For $\sigma=H_g(f^*c)$ we have
\[
                        \alpha^{n_B-k+1}\wedge\sigma=0 .
\]
At each point of $M$ we choose a complement of the vertical tangent
space and decompose $\sigma$ according to vertical degree. The component
with vertical degree $j>0$ has horizontal degree $k-j$. Exterior
multiplication by $\alpha^{n_B-k+1}$ is injective in this horizontal
degree by linear hard Lefschetz, since $n_B-k+1\leq n_B-(k-j)$.
Consequently $\sigma$ is horizontal. It is also closed, hence basic by
Cartan's formula and connectedness of the fibers.

Writing $\sigma=f^*\sigma_B$, we obtain $[\sigma_B]_{\BC}=c$
by the injectivity of $f^*$ in Bott--Chern cohomology
(Proposition~\ref{evaluation}). The descended forms constitute a bigraded
algebra of closed representatives containing $\omega_b$. The preceding
primitivity relation descends as well. The Weil formula for the Hodge
star on the Lefschetz summands now shows that this algebra is preserved
by $*_{\omega_b}$. Its elements are therefore harmonic and exhaust the
harmonic space of $\omega_b$. This proves geometric formality.
\end{proof}

\begin{cor}\label{product}
If $X$ is a compact K\"ahler manifold, $Y$ is a compact complex
manifold and $X\times Y$ is geometrically Bott--Chern formal, then
$X$ admits a geometrically formal K\"ahler metric.
\end{cor}
\begin{proof}
We apply Proposition~\ref{descent} to the projection onto $X$, taking for
$\nu$ the pullback of a volume form on $Y$.
\end{proof}

\begin{rem}
For $Y$ a point we recover the K\"ahler case of
\cite[Theorem~4.1]{GZ26}. In Corollary~\ref{product}, $Y$ need not
belong to Fujiki's class $\mathcal C$ and $g$ need not be a product
metric. The hypothesis on the fibers in Proposition~\ref{descent}
cannot be assumed for a general Tits fibration. For instance, the
elliptic fibers of a Hopf surface over $\CP^1$ are null-homologous.
\end{rem}

\section{Holomorphic principal torus bundles}\label{sec:torus}

Let us consider a holomorphic principal torus bundle $\pi:M\to B$
with fiber $T=V/\Gamma$ of complex dimension $d$ over a compact
K\"ahler manifold $B$ of complex dimension $n_B$, so that $n=\dim_\C M=n_B+d$. We write
\[
      c(\pi)\in H^2(B,\Gamma),\qquad
      W_\pi=\{\lambda_*c(\pi)\mid\lambda\in V^\vee\}
\]
as in the introduction. More explicitly, $c(\pi)$ is the image of
the class of the bundle by the connecting homomorphism associated to
the exact sequence of sheaves
\begin{equation}\label{exp}
 0\longrightarrow\underline\Gamma\longrightarrow
 \cO_B\otimes_\C V\longrightarrow\cO_B(T)\longrightarrow0 ,
\end{equation}
where $\cO_B(T)$ is the sheaf of holomorphic maps to $T$. We assume in
this section that the real components of $c(\pi)$ are of type $(1,1)$.
This is automatic for flag manifolds, since $H^2(B,\C)=H^{1,1}(B,\C)$.

\subsection{Connections and curvature classes}
We first specify the connection forms used in the sequel. We fix a basis
$\lambda_1,\ldots,\lambda_d$ of $V^\vee$. Up to the common sign in the
convention for the characteristic class, the classes
$(\lambda_j)_*c(\pi)$ are represented by $\lambda_j(F)$, where $F$
is the curvature of a $V$-valued connection on the bundle.

\begin{lem}\label{adapt}
Given any closed representatives $C_j$ of type $(1,1)$ of the above
curvature classes, there are $T$-invariant connection forms
$\theta_j\in\A^{1,0}(M)$ restricting to $\lambda_j$ on the fibers and
satisfying
\begin{equation}\label{connection}
      \partial\theta_j=0,\qquad
      \db\theta_j=\pi^*C_j,\qquad 1\leq j\leq d .
\end{equation}
\end{lem}
\begin{proof}
We choose the horizontal distribution orthogonal to the fibers with
respect to a $T$-invariant Hermitian metric. It is $J$-invariant and
defines connection forms $\theta_j^0$ of type $(1,0)$. Their
differentials are basic, say $d\theta_j^0=\pi^*F_j$, where $F_j$ has
no $(0,2)$-component. By the definition of the curvature classes,
$C_j-F_j=d\gamma_j$ for some complex one-form $\gamma_j$ on $B$.
Then $\db\gamma_j^{0,1}=0$. Since $B$ is K\"ahler we may write
$\gamma_j^{0,1}=h_j+\db u_j$, where $h_j$ is a $d$-closed
$(0,1)$-form. Thus $\gamma_j-h_j-du_j$ has type $(1,0)$ and the same
differential as $\gamma_j$. Adding its pullback to $\theta_j^0$ gives
the desired forms.
\end{proof}

The following condition will be used repeatedly.
\begin{equation}\label{mixed}
       [C_i]\wedge[\overline{C_j}]=0\quad\text{in }H^{2,2}(B),
          \qquad 1\leq i,j\leq d .
\end{equation}
It depends only on the bundle with its fixed fiber complex structure
and amounts to $W_\pi\overline{W_\pi}=0$.

\begin{prop}\label{necessity}
If $M$ admits either a geometrically Bott--Chern formal metric or a
Hermitian metric satisfying $\ddb\omega^d=0$, then \eqref{mixed} holds.
Conversely, \eqref{mixed} implies the existence of a pluriclosed metric
on $M$.
\end{prop}
\begin{proof}
If $n_B=0$, then $M$ is a complex torus and the assertion is immediate.
We may therefore assume $n_B>0$. The connection equations give
\begin{equation}\label{curvprod}
    \ddb(\theta_i\wedge\overline{\theta_j})
                 =\pi^*(C_i\wedge\overline{C_j}).
\end{equation}
If $M$ is geometrically Bott--Chern formal, we conclude by the
injectivity in Proposition~\ref{evaluation}.

We now assume that $\ddb\omega^d=0$. For any
K\"ahler form $\omega_B$ on $B$,
\[
                 \int_M\pi^*\omega_B^{n_B}\wedge\omega^d>0 .
\]
By integration by parts $[\pi^*\omega_B^{n_B}]_{\BC}\ne0$. Poincar\'e
duality on $B$ gives the injectivity of $\pi^*$ in Bott--Chern
cohomology, as in Proposition~\ref{evaluation}. This proves
\eqref{mixed} in the second case as well.

Conversely, $Q=\sum_j C_j\wedge\overline{C_j}$ is a real, exact
$(2,2)$-form. By the $\ddb$-lemma, $Q=\ddc\gamma$ for a real
$(1,1)$-form $\gamma$ on $B$. We fix a K\"ahler form $\omega_B$ on $B$.
For $A>0$ sufficiently large the form
\[
       \omega=\pi^*(A\omega_B+\gamma)
                  +\ii\sum_{j=1}^d\theta_j\wedge\overline{\theta_j}
\]
is positive definite. By \eqref{curvprod},
$\ddb\omega=\pi^*(\ddb\gamma+\ii Q)=0$.
\end{proof}

\begin{rem}\label{singlepower}
Only the power of order equal to the fiber dimension is involved in the
second assertion of necessity. In particular, if the fiber is elliptic,
the existence of a pluriclosed metric already implies \eqref{mixed}.
The construction of pluriclosed metrics on torus bundles via a curvature
identity is related to \cite{FGV19}. The condition here concerns every
mixed product separately.
\end{rem}

\subsection{The harmonic forms of a connection metric}
From now on we assume that $B$ admits a geometrically formal K\"ahler
metric $g_B$ with K\"ahler form $\omega_B$. By Lemma~\ref{adapt} we may
choose the $C_j$ harmonic with respect to $g_B$. We denote by
$\HH^{\bullet,\bullet}(B,g_B)$ the bigraded algebra of complex-valued
de Rham harmonic forms on $B$ and set
\begin{equation}\label{model}
 \alg=\pi^*\HH^{\bullet,\bullet}(B,g_B)\otimes
 \bigwedge\langle\theta_1,\ldots,\theta_d,
                  \overline{\theta_1},\ldots,\overline{\theta_d}\rangle
 \ \subseteq\ \A^{\bullet,\bullet}(M).
\end{equation}
By \eqref{connection}, $\alg$ is a bidifferential bigraded subalgebra.
This is a realization by differential forms of the torus bundle model
of Tanr\'e \cite{Tan94}. We include the argument that the model computes
the relevant cohomologies, since we will need the particular choice of
representatives in \eqref{model}.

\begin{lem}\label{modeliso}
The inclusion \eqref{model} induces isomorphisms in Dolbeault,
Bott--Chern and Aeppli cohomology.
\end{lem}
\begin{proof}
First, the inclusion of the $T$-invariant forms in
$\A^{\bullet,\bullet}(M)$ induces an isomorphism in Dolbeault
cohomology. Injectivity follows by averaging a primitive. For
surjectivity, we choose a $T$-invariant Hermitian metric on $M$.
The torus acts unitarily on each space of Dolbeault harmonic forms.
If a nonzero harmonic form $\sigma$ belongs to a nontrivial character,
there exists a real fundamental vector field $X$ for which
\[
            \mathcal L_X\sigma=\ii a\sigma,\qquad
            \mathcal L_{JX}\sigma=\ii b\sigma,\qquad
                     a,b\in\R,\quad a\ne0 .
\]
Here $JX$ is also fundamental, since the action is holomorphic in
the torus variable. The vector field $\bar Z=(X+\ii JX)/2$ is
antiholomorphic, so $\partial\iota_{\bar Z}+\iota_{\bar Z}\partial=0$.
Since $\db\sigma=0$, Cartan's formula gives
\[
          \tfrac12(\ii a-b)\sigma
              =\mathcal L_{\bar Z}\sigma=\db(\iota_{\bar Z}\sigma),
\]
a contradiction. Thus all Dolbeault harmonic forms for this metric
are invariant.

The connection gives a unique expression for each invariant form as
a sum of products of pullbacks of forms on $B$ with exterior monomials
in $\theta_j,\overline{\theta_j}$. We filter the invariant forms and
$\alg$ by the increasing number of connection factors, i.e., the
$p$-th filtered space consists of terms with at most $p$ such factors.
On the associated graded spaces the differential $\db$ acts only on
the base, by \eqref{connection}. The inclusion therefore induces an
isomorphism in $\db$-cohomology on each graded piece, by the K\"ahler
identities on $B$. The filtrations are finite, so the same holds for
the inclusion of the two complexes. Both inclusions commute with
conjugation and hence also induce isomorphisms in $\partial$-cohomology.
The assertion for Bott--Chern and Aeppli cohomology follows from the
$E_1$-isomorphism criterion for bounded double complexes
\cite{Ste21,MS24}.
\end{proof}

\begin{thm}\label{bundle}
For a holomorphic principal complex torus bundle $\pi:M\to B$ of
fiber dimension $d$ with real characteristic classes of type $(1,1)$
over a compact geometrically formal K\"ahler manifold $B$, the
following conditions are equivalent.
\begin{enumerate}
\item $M$ is geometrically Bott--Chern formal.
\item $M$ is ABC-geometrically formal.
\item $M$ admits a Hermitian metric satisfying \eqref{GL}.
\item $M$ admits a Hermitian metric satisfying $\ddb\omega^d=0$.
\item $W_\pi\overline{W_\pi}=0$.
\end{enumerate}
If these conditions hold, the connection metric $g$ with fundamental
form
\begin{equation}\label{metric}
       \omega=\pi^*\omega_B+\ii\sum_{j=1}^d
                                 \theta_j\wedge\overline{\theta_j}
\end{equation}
satisfies \eqref{GL} and
\begin{equation}\label{harmmodel}
   \hBC(M,g)+\hA(M,g)=\alg,\qquad \hBC(M,g)=\alg\cap\ker\partial\cap\ker\db .
\end{equation}
\end{thm}

\begin{proof}
We have (ii)$\Rightarrow$(i) and (iii)$\Rightarrow$(iv), with the
extreme powers $0$ and $\dim_\C M$ understood to be automatic.
Proposition~\ref{necessity} gives both (i)$\Rightarrow$(v) and
(iv)$\Rightarrow$(v).

If (v) holds, each $C_i\wedge\overline{C_j}$ is harmonic with respect to
$g_B$, since $g_B$ is geometrically formal. By \eqref{mixed},
\begin{equation}\label{pointwise}
                    C_i\wedge\overline{C_j}=0
             \qquad\text{as a differential form on }B .
\end{equation}
If we consider a harmonic form $\eta$ on $B$, then
$\partial\eta=\db\eta=0$ by the K\"ahler identities. Thus in the
expansion of $\ddb(\pi^*\eta\wedge\theta_I\wedge\overline{\theta_J})$,
the only possibly nonzero terms arise by applying $\db$ to a factor
$\theta_i$ and $\partial$ to a factor $\overline{\theta_j}$. Each
contains $\pi^*(C_i\wedge\overline{C_j})$, whence $\ddb\alg=0$.

For the metric \eqref{metric}, the horizontal and vertical
distributions are orthogonal. Up to the usual sign, the Hodge star on
each decomposable term in \eqref{model} is the product of the star on
the base and the star of the fixed Hermitian product on $V$. Both
preserve the respective factors in \eqref{model}. Consequently
$*_g\alg=\alg$. Lemmas~\ref{criterion} and~\ref{modeliso} give (ii)
and \eqref{harmmodel}. Finally, $\omega_B$ is harmonic, so that
$\omega\in\alg$. Remark~\ref{remark:omega} proves (iii).
\end{proof}

\begin{cor}\label{elliptic}
Under the assumptions of Theorem~\ref{bundle}, if $d=1$, then $M$
admits a geometrically Bott--Chern formal metric if and only if it
admits a pluriclosed metric.
\end{cor}

\begin{rem}
Compact Hermitian symmetric spaces with their symmetric metrics satisfy
the assumption on $B$. Indeed, their harmonic forms are parallel.
In Theorem~\ref{bundle}, only the harmonicity of products is used to
pass from \eqref{mixed} to \eqref{pointwise}.
\end{rem}

We record also the following product property. It will be useful when
comparing \eqref{GL} and geometric Bott--Chern formality.

\begin{prop}\label{prodconv}
If $(X,g_X)$ is a compact geometrically formal K\"ahler manifold and
$(Y,g_Y)$ is a compact geometrically Bott--Chern formal Hermitian
manifold, then $g_X\oplus g_Y$ is geometrically Bott--Chern formal.
If $g_Y$ satisfies \eqref{GL}, then so does the product metric.
\end{prop}
\begin{proof}
The inclusion
\[
 \HH^{\bullet,\bullet}(X,g_X)\otimes\A^{\bullet,\bullet}(Y)
                  \longrightarrow \A^{\bullet,\bullet}(X\times Y)
\]
is an isomorphism in Dolbeault cohomology by the K\"unneth formula.
It commutes with conjugation, and hence is an isomorphism in
Bott--Chern cohomology as well \cite{Ste21,MS24}. The differentials on the
first factor vanish. Thus external products of harmonic representatives
on the two factors give a basis of Bott--Chern cohomology if we start
with bases of the respective harmonic spaces. These products are
Bott--Chern harmonic for the product metric, since they are closed and
their Hodge stars are $\ddb$-closed by the product formula for the star.
The result follows by taking wedge products. The last assertion follows
by expanding the powers of $\omega_X+\omega_Y$ and using $d\omega_X=0$.
\end{proof}

For $Y$ K\"ahler the first assertion was proved in
\cite[Proposition~5.3]{GZ26}.

\section{Geometric Bott--Chern formality on \texorpdfstring{$C$}{C}-spaces}\label{sec:cspaces}

\subsection{The characteristic class}
Lauret \cite{Lau26} studied the Bott--Chern and Aeppli cohomologies
of $C$-spaces and the existence of pluriclosed metrics on them.
In real dimensions $6$, $8$ and $10$, Lauret and Montedoro \cite{LM26}
classified $C$-spaces up to finite covers and equivariant diffeomorphisms.

We recall a few facts on the structure of $C$-spaces
\cite{Wan54,Ver09,FGV19,Lau26}. The Tits fibration of a compact
homogeneous complex manifold is a homogeneous holomorphic fibration
over a rational homogeneous space with complex parallelizable fiber.
In the case of a transitive compact group the fiber is a complex
torus. Indeed, the stabilizer of a point of the base acts transitively
on the fiber $Y$. By parallelizability and compactness, evaluation at
any point identifies the space of holomorphic vector fields on $Y$
with its holomorphic tangent space at that point. Hence the underlying
real Lie algebra of holomorphic vector fields on $Y$ is a quotient of
a compact Lie algebra. A complex Lie algebra of compact type is
abelian, since both $\operatorname{ad}_X$ and
$\ii\operatorname{ad}_X$ have purely imaginary spectrum and are
diagonalizable. This gives the assertion. Moreover, the group of
holomorphic automorphisms of a complex torus modulo translations is
discrete. Since the base is simply connected, the structure group
reduces to translations.

We will use two other standard properties of flag manifolds. First,
the base is a product $B=B_1\times\cdots\times B_s$ of
positive-dimensional flag manifolds of simple groups, called the
\emph{simple factors} of $B$. Second, the Schubert cell decomposition
gives torsion-free integral cohomology concentrated in even degrees
and the cohomology over $\C$ is of type $(p,p)$. In particular,
$H^1(B,\cO_B)=H^2(B,\cO_B)=0$. Thus \eqref{exp} gives an isomorphism
\begin{equation}\label{classify}
                    H^1(B,\cO_B(T))\simeq H^2(B,\Gamma).
\end{equation}
It follows that the characteristic class determines the holomorphic
principal $T$-bundle. In particular, if this class is pulled back from
a subproduct of $B$, the holomorphic bundle is itself a pullback.
This observation will be used with the entire fiber torus $T$, without
decomposing it as a product of complex subtori.

\begin{lem}\label{curvatureflag}
We assume that each simple factor $B_j$ has Picard number one.
We denote by $x_j$ both the positive integral generator of
$H^2(B_j,\Z)$ and its pullback to $B$, and we write
\begin{equation}\label{lattice}
                         c(\pi)=\sum_{j=1}^s x_j\otimes v_j,
                   \qquad v_j\in\Gamma\subset V.
\end{equation}
Then $W_\pi\overline{W_\pi}=0$ if and only if, up to reordering the
factors, one of the following holds.
\begin{enumerate}
\item All $v_j$ vanish.
\item Only $v_1$ is nonzero and $B_1=\CP^1$.
\item Only $v_1,v_2$ are nonzero, $B_1=B_2=\CP^1$ and
\begin{equation}\label{pair}
                  v_2=\ii t v_1\quad\text{for some }t\in\R\setminus\{0\}.
\end{equation}
\end{enumerate}
\end{lem}
\begin{proof}
For $\lambda\in V^\vee$ we set $u=\sum_j\lambda(v_j)x_j$. We have
\[
 u\wedge\bar u=\sum_j|\lambda(v_j)|^2 x_j^2
  +2\sum_{j<k}\Rea\!\left(\lambda(v_j)\overline{\lambda(v_k)}\right)x_jx_k .
\]
The displayed terms lie in distinct K\"unneth summands. If
$\dim_\C B_j\geq2$, then $x_j^2\ne0$, since $x_j$ is a K\"ahler class.
Consequently $v_j=0$ for every such $j$. A one-dimensional flag
manifold is $\CP^1$.

If $v_j$ and $v_k$ are both nonzero, they must be complex linearly
dependent. Otherwise we could take $\lambda(v_j)=\lambda(v_k)=1$. Writing
$v_k=zv_j$, the coefficient of $x_jx_k$ gives $\Rea z=0$. Three
nonzero vectors are impossible, since the ratio of two nonzero purely
imaginary numbers is real. This proves necessity. Conversely, in
each case $W_\pi$ is zero or a line, and the same computation shows
that the product of a generator with its conjugate vanishes.
\end{proof}

\subsection{Proof of the characterization}
\begin{proof}[Proof of Theorem~\ref{main}]
The implication (ii)$\Rightarrow$(i) follows from
Definition~\ref{def:formality}. If (i) holds, Corollary~\ref{flagimages}
applied to the Tits fibration gives the asserted description of $B$.
Moreover, $W_\pi\overline{W_\pi}=0$ by Proposition~\ref{necessity}.
This proves (iii). Conversely, by Theorem~\ref{targets} the base in
(iii) admits a geometrically formal K\"ahler metric. Thus
Theorem~\ref{bundle} gives (ii) and the assertion on \eqref{GL}.

We verify that the metric may be chosen $G$-invariant. If $B$ is a
point, $M$ is a complex torus and the connected group $G$ acts by
translations, so we take a flat Hermitian metric. Otherwise, as a
flag manifold, $B$ is Fano. Each of the factors in (iii) admits a
geometrically formal K\"ahler--Einstein metric. For a symmetric
factor we use its symmetric metric, and for $Z$ we use a homogeneous
K\"ahler--Einstein metric \cite{AB03}, which is geometrically formal
by the proof of Theorem~\ref{targets}. We normalize each factor so
that its Ricci form is its K\"ahler form. Averaging the product form over
$G$ gives a $G$-invariant K\"ahler form $\omega_B$ in $2\pi c_1(B)$.
Its Ricci form satisfies
\[
                       \rho_{\omega_B}-\omega_B=\ddc u .
\]
Averaging $u$ gives a constant potential, since the left-hand side is
invariant and $G$ acts transitively on $B$. Therefore
$\rho_{\omega_B}=\omega_B$. By the uniqueness theorem of Bando and Mabuchi
\cite{BM87}, $\omega_B$ is the pullback of the product form by a
holomorphic automorphism, and is geometrically formal.

Finally, the action of $G$ on $M$ commutes with the fiber translations.
Indeed, in holomorphic bundle charts the linear part of the map
between fibers induced by an element of $G$ takes values in the
discrete group of automorphisms of $T$ fixing the origin. This linear
part is independent of the charts, since they differ by translations.
It is the identity by connectedness of $G$. The harmonic curvature
forms for $\omega_B$ are $G$-invariant, since $G$ acts trivially in
cohomology. Averaging the forms $\theta_j$ over $G$ therefore preserves
\eqref{connection} and their restrictions to the fibers. Applying
Theorem~\ref{bundle} with these data gives the required metric.
\end{proof}

\begin{cor}\label{explicit}
A $C$-space is geometrically Bott--Chern formal if and only if every
simple factor of its Tits base is an irreducible Hermitian symmetric
space of compact type or $Z$, and the characteristic class is one of
the three types of Lemma~\ref{curvatureflag}. In this case
\[
        B=F\times(\CP^1)^r,\qquad 0\leq r\leq2 ,
\]
where the $r$ projective lines are precisely the factors with nonzero
$v_j$ in \eqref{lattice}. There is a biholomorphism of bundles
\begin{equation}\label{split}
 M\simeq F\times Y,\qquad \pi=\mathrm{id}_F\times q ,
\end{equation}
where $q:Y\to(\CP^1)^r$ is a holomorphic principal $T$-bundle.
For $r=0$ we have $Y=T$.
\end{cor}
\begin{proof}
If $M$ is geometrically Bott--Chern formal, we apply
Corollary~\ref{flagimages} to the compositions $M\to B\to B_j$.
By the proof of Theorem~\ref{targets}, each such simple factor has
Picard number one. The equivalence now follows from
Theorem~\ref{main} and Lemma~\ref{curvatureflag}. Since
$c(\pi)$ is pulled back from $(\CP^1)^r$, \eqref{classify} gives
\eqref{split}.
\end{proof}

\begin{cor}\label{balance}
A geometrically Bott--Chern formal $C$-space admits a balanced metric
if and only if it is K\"ahler.
\end{cor}
\begin{proof}
If $r=0$ in \eqref{split}, then $M=F\times T$ is K\"ahler.
Otherwise, the vectors $v_1,\ldots,v_r$ in Lemma~\ref{curvatureflag}
are real linearly independent. Applying a real linear functional on
$V$ which sends $v_1$ to $1$ and the other vectors to $0$, we see that
$\pi^*x_1$ is zero in real de Rham cohomology. Indeed, the pullback
of the characteristic class to the total space vanishes. The pullback
$\beta$ of a Fubini--Study form from the first of these projective
lines is therefore exact and semipositive of rank one. If $\omega$
were a balanced Hermitian form on $M^n$, we would have
\[
              0<\int_M\beta\wedge\omega^{n-1}=0
\]
by Stokes' theorem, a contradiction. The converse is immediate.
\end{proof}

\subsection{The factor over the projective lines}
For completeness, we describe the relation of \eqref{split} with
the Lie group description of homogeneous pluriclosed manifolds
\cite{FGV19,Lau26}. The following construction also keeps track of
the complex structure in the presence of a central torus.

\begin{prop}\label{cover}
In \eqref{split} the manifold $Y$ has a finite unramified holomorphic
covering by a compact Lie group with left-invariant complex structure
and Lie algebra
\begin{equation}\label{coveralg}
                  \su(2)^r\oplus\R^{2d-r},\qquad d=\dim_\C T .
\end{equation}
If $M$ has finite fundamental group, then either $M$ is a flag
manifold or it has a finite unramified holomorphic covering by
$F\times(S^3\times S^3)$, endowed on the second factor with the
Calabi--Eckmann structure determined by \eqref{pair}.
\end{prop}
\begin{proof}
For $r=0$ we have $Y=T$ and the identity gives the covering.
For $r>0$, set $D=(\R/\Z)^r$. Let us consider the
product of the Hopf fibrations
\[
               D\lhook\joinrel\longrightarrow\SU(2)^r
                    \longrightarrow(\CP^1)^r .
\]
We choose the signs of the circle generators so that the corresponding
characteristic classes are $x_1,\ldots,x_r$. The homomorphism
$\varphi:D\to T$ induced by $e_j\mapsto v_j$ has finite kernel by
real linear independence. We consider the associated bundle
\[
   Y'=(\SU(2)^r\times T)/D,\qquad
             (a,z)\cdot h=(ah,z-\varphi(h)).
\]
Its characteristic class is $\sum_jx_j\otimes v_j$. The standard
invariant connections of the Hopf fibrations induce a connection
whose curvature has type $(1,1)$. We lift the complex structure of the
base horizontally and use the given complex structure of $T$
vertically. The resulting almost complex structure is integrable.
Indeed, a local coframe of type $(1,0)$ is obtained from the base
coframe and the complex connection forms, whose differentials have
no $(0,2)$-component. Translations by $T$ preserve this structure
and the orbit maps are holomorphic, so the action is holomorphic.
Local holomorphic sections of the submersion give holomorphic
bundle charts. It follows from \eqref{classify} that $Y'\simeq Y$ as holomorphic
principal bundles.

A rational complement of the real span of $v_1,\ldots,v_r$ in
$\Gamma\otimes_\Z\R$ determines a real subtorus $T'\subseteq T$
complementary to $\varphi(D)$ up to finite intersection.
The action of $\SU(2)^r\times T'$
on $Y'$ by left multiplication and translations is transitive and
holomorphic. The stabilizer of $[1,0]$ is finite, since it is
parametrized by $\varphi^{-1}(T')$. Thus the orbit map is a finite
covering, and the lifted complex structure is left-invariant.
This proves \eqref{coveralg}. Over the identity of $(\CP^1)^r$ the
map on fibers is the isogeny
\[
 D\times T'\longrightarrow T,\qquad (h,z')\longmapsto\varphi(h)+z',
\]
where the source carries the lifted fiber complex structure. In
particular, the circle generators map to $v_1,\ldots,v_r$.

If $\pi_1(M)$ is finite, the covering just obtained forces $2d=r$.
For $r=0$ this gives $d=0$. Otherwise $r=2$, $d=1$, and the lifted
fiber has period lattice generated by $v_1,v_2$. In the coordinate
in which $v_1=1$, the second period is $\ii t$ by \eqref{pair}.
The induced complex structure is the one obtained from the two
Hopf fibrations with this fiber complex structure.
\end{proof}

\begin{cor}\label{simultaneous}
Every geometrically Bott--Chern formal $C$-space admits an
ABC-geometrically formal Hermitian metric satisfying \eqref{GL}
which is also geometrically formal in the Riemannian sense.
\end{cor}
\begin{proof}
By \eqref{split} it suffices to construct the metric on $Y$. We use
the associated bundle of Proposition~\ref{cover} and fix a Hermitian
inner product on $V$. The vectors $v_1,\ldots,v_r$ are mutually
orthogonal for the underlying real inner product, by \eqref{pair}
when $r=2$. We denote by $V_0$ the orthogonal complement of their real
span. On each projective line we rescale the Fubini--Study metric so
that the standard Hopf connection with circle generator of length
$|v_j|$ gives the round metric on $S^3$. With the chosen fiber metric,
the map
\[
             \SU(2)^r\times V_0\longrightarrow Y,\qquad
                   (a,u)\longmapsto[a,u\bmod\Gamma]
\]
is surjective since $V=\Span_\R\{v_1,\ldots,v_r\}\oplus V_0$.
It is a local isometry for the product of the round and Euclidean
metrics on the left and the connection metric on the right. Indeed,
the Hopf horizontal spaces map isometrically onto the horizontal
space of $q$, and the vertical generators map to the $v_j$.
Thus the curvature operator on $Y$ is nonnegative, so its de Rham
harmonic forms are parallel by the Bochner formula.

We take the product with a geometrically formal K\"ahler metric on $F$.
The harmonic forms of a Riemannian product give geometric formality.
This product metric is also a connection metric as in
Theorem~\ref{bundle} for $\pi$, since the Hopf curvatures are harmonic
on the base. The other assertions follow from that theorem.
\end{proof}

\subsection{Finite coverings}
We next show that passing to a covering as in
Proposition~\ref{cover} preserves geometric Bott--Chern formality.
The key point is that the base of the Tits fibration is simply
connected.

\begin{cor}\label{finite}
For a connected finite unramified holomorphic covering
$p:\widetilde M\to M$ of a $C$-space, $M$ is geometrically
Bott--Chern formal if and only if $\widetilde M$ is. The same holds for ABC-geometric
formality. Moreover, a metric on $M$ has either property if and only
if its pullback by $p$ has the corresponding property.
\end{cor}
\begin{proof}
Since $B$ is simply connected, the homotopy sequence of $\pi$ gives
a surjection
\[
                  \Gamma=\pi_1(T)\longrightarrow\pi_1(M).
\]
In particular, $\pi_1(M)$ is abelian, the covering is regular and
the inverse image of each fiber is connected. We denote by
$\widetilde\Gamma$ the inverse image of $p_*\pi_1(\widetilde M)$
under this surjection.
The action of $V$ on $M$ by fiber translations lifts to an action on
$\widetilde M$, since $V$ is simply connected. More explicitly, we lift
the map $(v,\tilde x)\mapsto [v]\cdot p(\tilde x)$ to agree with the
identity at $v=0$. Uniqueness of lifts gives the action law, and the
lift is holomorphic since $p$ is locally biholomorphic. Its stabilizer
at every point is $\widetilde\Gamma$, by the lifting criterion for
loops in a fiber. Thus
\[
       \widetilde\pi=\pi\circ p:\widetilde M\longrightarrow B
\]
is a holomorphic principal $\widetilde T=V/\widetilde\Gamma$-bundle,
and the deck group is $\Gamma/\widetilde\Gamma\subseteq\widetilde T$.
The coefficient map $\widetilde\Gamma\to\Gamma$ sends
$c(\widetilde\pi)$ to $c(\pi)$, so $W_{\widetilde\pi}=W_\pi$.
If either total space is geometrically Bott--Chern formal,
Corollary~\ref{flagimages} and Theorem~\ref{targets} give a geometrically
formal K\"ahler metric on the common base (trivially so for a point).
Proposition~\ref{necessity} gives the mixed product condition for
both bundles. By Theorem~\ref{bundle} both total spaces are then
ABC-geometrically formal. This proves the existence assertions.

For the metric assertion, the first part of the proof of
Lemma~\ref{modeliso} shows that $\widetilde T$ acts trivially on
Dolbeault cohomology. This argument only uses the holomorphic torus
action. By averaging over the deck group, $p^*$ induces an isomorphism
in Dolbeault cohomology, hence also in Bott--Chern and Aeppli
cohomology by conjugation and \cite{Ste21,MS24}. For any Hermitian metric
$g$ on $M$, pullback intertwines the corresponding Laplacians since
$p$ is a local holomorphic isometry for $p^*g$. Equality of the
dimensions gives
\[
 \hBC(\widetilde M,p^*g)=p^*\hBC(M,g),\qquad
 \hA(\widetilde M,p^*g)=p^*\hA(M,g).
\]
The conclusion follows from Definition~\ref{def:formality}.
\end{proof}

\section{Compact Lie groups}\label{sec:lie}

Let us consider a compact connected Lie group $G$ endowed with a left-invariant
complex structure $J$. By the description of invariant complex
structures on compact Lie groups \cite{Sam53,Wan54,Pit88}, there is a
maximal torus $T$ of $G$ such that $\ta$ is $J$-invariant and
$\operatorname{Ad}(T)$ commutes with $J$. For a suitable choice of
positive roots, the projection
\[
           \pi:G\longrightarrow G/T=B
\]
is the holomorphic principal torus bundle over the corresponding full
flag manifold. The space $V$ of the preceding sections is now
$(\ta,J|_{\ta})$. We write
\[
       \g=\z\oplus\g_1\oplus\cdots\oplus\g_s,\qquad
       \ta=\z\oplus\ta_1\oplus\cdots\oplus\ta_s ,
\]
where $\z$ is the center and $\g_j$ are the simple ideals. The
decomposition of $\ta$ is a decomposition of real vector spaces.
We denote by $G_j$ the simply connected compact Lie group with Lie
algebra $\g_j$ and by $T_j$ the maximal torus with Lie algebra
$\ta_j$. Then $B=\prod_{j=1}^s G_j/T_j$.

\begin{lem}\label{transgression}
The real characteristic homomorphism
\[
 \tau:\ta^*\longrightarrow H^2(B,\R),\qquad
                    \xi\longmapsto\xi_*c(\pi)
\]
vanishes on $\z^*$ and restricts to an isomorphism
$\ta_j^*\to H^2(G_j/T_j,\R)$ for each $j$. In particular,
\begin{equation}\label{spanW}
                     W_\pi+\overline{W_\pi}=H^2(B,\C).
\end{equation}
\end{lem}
\begin{proof}
The multiplication map $Z(G)^0\times\prod_j G_j\to G$ is a finite
covering inducing an isogeny of maximal tori and the identity on the
flag base. By naturality we may compute the real characteristic
homomorphism on this product. The central torus gives a trivial
bundle. On the $j$-th factor $\tau$ is, up to sign, the transgression
of the bundle $G_j\to G_j/T_j$. This is an isomorphism by the
low-degree exact sequence, since $H^1(G_j,\R)=H^2(G_j,\R)=0$.
Finally, $W_\pi$ is the image of the $(1,0)$-part of the complexified
dual of $\ta$ under $\tau_\C$. This proves \eqref{spanW}.
\end{proof}

\begin{proof}[Proof of Theorem~\ref{lie}]
We assume that $(G,J)$ is geometrically Bott--Chern formal. Each full
flag factor has Picard number $\rk G_j$ by Lemma~\ref{transgression}.
Applying Corollary~\ref{flagimages} to $G\to B\to G_j/T_j$ and using
the proof of Theorem~\ref{targets}, we obtain $\rk G_j=1$. Hence
$\g_j=\su(2)$ and $B=(\CP^1)^s$. In the notation of \eqref{lattice},
$v_j$ spans the real line $\ta_j$ by Lemma~\ref{transgression}.
In particular, none of the $v_j$ vanishes. By Theorem~\ref{main} and
Lemma~\ref{curvatureflag} we have $s\leq2$, and if $s=2$,
\[
 W_\pi=\{\lambda(v_1)x_1+\lambda(v_2)x_2\mid\lambda\in V^\vee\}
       =\C(x_1+\ii t x_2)
\]
for a nonzero real number $t$. The dimension of the center has the
stated parity since $G$ is even-dimensional.

Conversely, in the abelian case we can take a flat Hermitian metric.
In case~(ii) the mixed products vanish for dimensional reasons, and in
case~(iii) they vanish since
\[
                 (x_1+\ii t x_2)(x_1-\ii t x_2)=0 .
\]
We endow $B$ with the product of the Fubini--Study metrics. The harmonic
curvature forms $C_j$ are linear combinations of the corresponding
K\"ahler forms and are $G$-invariant. Since left translations commute
with the right $T$-action and are holomorphic, averaging the connection
forms of Lemma~\ref{adapt} over $G$ preserves \eqref{connection} and
their restrictions to the fibers. Theorem~\ref{bundle} now gives a
left-invariant metric with the required properties.
\end{proof}

Theorem~\ref{lie} allows us to reformulate Theorem~\ref{main} in
terms of finite coverings.

\begin{cor}\label{oldform}
A $C$-space is geometrically Bott--Chern formal if and only if it
admits a finite unramified holomorphic covering by a product
$F\times G$, where $F$ is a flag manifold admitting a geometrically
formal K\"ahler metric and $G$ is a compact connected Lie group
with a left-invariant complex structure $J$ such that $(G,J)$
satisfies one of the conditions in Theorem~\ref{lie}.
\end{cor}
\begin{proof}
For necessity we take $F$ as in \eqref{split} and the covering
$G\to Y$ of Proposition~\ref{cover}. For $r=0,1$, equation
\eqref{coveralg} gives cases \textup{(i)} and \textup{(ii)} of
Theorem~\ref{lie}, respectively. For $r=2$, the two circle generators
in $G$ map to $v_1,v_2$, so \eqref{pair} gives \textup{(iii)}.

Conversely, by Theorem~\ref{lie} and Proposition~\ref{prodconv}
the product $F\times G$ is geometrically Bott--Chern formal.
The conclusion follows from Corollary~\ref{finite}.
\end{proof}

\begin{rem}
In Theorem~\ref{lie}\textup{(iii)}, the condition on $W_\pi$ means precisely that
$v_2=tJv_1$. Thus the real plane $\ta_1\oplus\ta_2$ must be
$J$-invariant and $J$ must interchange the two lines. This formulation
does not require the center to be $J$-invariant.
\end{rem}

\subsection{A bound on the semisimple rank}
For the fibration $G\to G/T$, the vanishing of the mixed products
alone already gives a restriction on the rank.

\begin{prop}\label{ranklie}
For $(G,J)$ as above we set $d=\dim_\C T$. If $G$ admits a
Hermitian metric satisfying $\ddb\omega^d=0$, then
\[
                           \rk [G,G]\leq 2 .
\]
In particular, the bound holds for every $(G,J)$ admitting a metric
satisfying \eqref{GL}.
\end{prop}
\begin{proof}
We set $E_j=H^2(G_j/T_j,\R)$ and $E=\bigoplus_j E_j$. By Borel's
presentation of the cohomology of a full flag manifold \cite{Bor53},
the kernel of the cup product map
\[
                       \Sym^2 E\longrightarrow H^4(B,\R)
\]
is spanned by the invariant quadratic forms $Q_j\in\Sym^2 E_j$,
chosen positive definite on $E_j^*$. Indeed, each simple Weyl group
acts irreducibly on its reflection representation and has no invariant
linear forms. Its invariant quadratic forms are multiples of $Q_j$,
and there are no mixed quadratic relations.

We may assume $s>0$. By \eqref{spanW}, the projection of $W_\pi$ to
each $E_j\otimes\C$ is nonzero. We can therefore choose $u+\ii v\in
W_\pi$, $u,v\in E$, whose projections are all nonzero, by avoiding
finitely many proper subspaces. Proposition~\ref{necessity} implies
that $u^2+v^2$ vanishes in $H^4(B,\R)$. Thus, in $\Sym^2 E$,
\[
                        u^2+v^2=\sum_{j=1}^s a_jQ_j .
\]
Restriction to $E_j^*$ shows that $a_j>0$ for every $j$. The rank of
the right-hand side is $\dim E=\rk [G,G]$, whereas that of the
left-hand side is at most two.
\end{proof}

\section{Calabi--Eckmann manifolds and pluriclosed metrics}\label{sec:ex}

\subsection{Calabi--Eckmann manifolds}
For $u,v\geq0$, let us consider the product of the two Hopf fibrations
\[
             S^{2u+1}\times S^{2v+1}
                   \longrightarrow \CP^u\times\CP^v .
\]
We endow the total space with the Calabi--Eckmann complex structure
\cite{CE53} obtained by taking the horizontal lift of the product
complex structure and the complex structure of the elliptic curve
$\C/(\Z+\tau\Z)$ on the fiber, where $\Ima\tau\ne0$. We denote the
resulting manifold by $M_{u,v}^\tau$. Our convention for the parameter
is that the two oriented circle generators have periods $1,\tau$,
respectively, with the signs chosen as in Proposition~\ref{cover}.
In particular, the curvature class is
\[
                            C=x+\tau y,
\]
where $x,y$ denote the hyperplane classes pulled back from the two
factors. We set the class equal to zero when the corresponding factor
is a point.

\begin{cor}\label{ce}
The following are equivalent for $M_{u,v}^\tau$.
\begin{enumerate}
\item It admits a geometrically Bott--Chern formal metric.
\item It admits an ABC-geometrically formal metric.
\item It admits a metric satisfying \eqref{GL}.
\item It admits a pluriclosed metric.
\item $u,v\leq1$ and, if $u=v=1$, then $\Rea\tau=0$.
\end{enumerate}
Whenever these conditions hold, a single homogeneous metric can be
chosen in \textup{(i)}--\textup{(iv)}.
\end{cor}
\begin{proof}
The base admits the product of the Fubini--Study metrics. By
Theorem~\ref{bundle} with $d=1$, the first four conditions are all
equivalent to
\begin{equation}\label{CEclass}
           C\wedge\bar C=x^2+2\Rea(\tau)\,xy+|\tau|^2y^2=0 .
\end{equation}
The three terms belong to distinct K\"unneth summands. We have
$x^2=0$ if and only if $u\leq1$, and similarly for $y$. If $u=v=1$,
then $xy$ generates $H^4(\CP^1\times\CP^1,\R)$. This proves the
equivalence. The standard Hopf connections have invariant curvatures
proportional to the Fubini--Study forms, so that \eqref{metric} is
homogeneous.
\end{proof}

The restriction $u,v\leq1$ for the existence of a pluriclosed metric
was obtained by Cavalcanti \cite{Cav20}. For instance, on $S^1\times S^5$
the nonzero term $|\tau|^2y^2$ in \eqref{CEclass} rules out every
geometrically Bott--Chern formal Hermitian metric. On $S^3\times S^3$ the obstruction is entirely in the
mixed term. For $\tau=\ii$ one recovers the ABC-geometrically formal
example of \cite[Example~4.15]{MS24}. For $\tau=\ii+s$, $s\in\R$,
geometric Bott--Chern formality is lost as soon as $s\ne0$, in
accordance with the deformation phenomenon studied in \cite{TaTo17}.

\subsection{The case of Vaisman manifolds}
In the case of the standard Hopf manifold $S^1\times S^{2v+1}$,
the pullback of the Fubini--Study form is, up to scale, the transverse
K\"ahler form of the Vaisman structure. We can use this form even when
the canonical foliation of a Vaisman manifold has noncompact leaves.

\begin{prop}\label{vaisman}
If a compact complex manifold $(X,J)$ of complex dimension $n\geq3$
admits a Vaisman metric with nonzero Lee form, then $(X,J)$ admits
no geometrically Bott--Chern formal Hermitian metric.
\end{prop}
\begin{proof}
We denote by $\omega$ the fundamental form of the Vaisman metric, i.e.,
$d\omega=\theta\wedge\omega$ for a parallel Lee form $\theta$.
We normalize the metric so that $|\theta|=1$ and set $J\theta=-\theta
\circ J$. The transverse K\"ahler form is given by
\[
 \omega_T=\omega-\theta\wedge J\theta=-dJ\theta
            =2\ii\,\db\theta^{1,0}=-2\ii\,\partial\theta^{0,1},
\]
see \cite[Section~2]{IO23}. It is closed, semipositive and of constant
complex rank $n-1$. Since $d\theta=0$, we have
$\partial\theta^{1,0}=\db\theta^{0,1}=0$, whence
\begin{equation}\label{vaismansquare}
  4\ddb(\theta^{1,0}\wedge\theta^{0,1})
     =4\db\theta^{1,0}\wedge\partial\theta^{0,1}=\omega_T^2 .
\end{equation}
Thus $[\omega_T]^2_{\BC}=0$. As $n-1\geq2$, this contradicts
Proposition~\ref{rank} for any putative geometrically Bott--Chern
formal metric on $X$.
\end{proof}

\begin{rem}
Proposition~\ref{vaisman} gives a different conclusion from the implication
\textup{(1)}$\Rightarrow$\textup{(4)} of Theorem~6.6 in \cite{IO23}.
In the cohomologically Hopf case, the transverse form $\omega_T$, denoted there by $\omega$, occurs in the displayed basis
of Bott--Chern harmonic forms. For $n>2$ its square is nonzero as a
form and is $\ddb$-exact by \eqref{vaismansquare}. Hence this basis
does not span an algebra. The obstruction disappears in dimension two,
where $\omega_T^2$ vanishes identically.
\end{rem}

\subsection{Threefolds}
We obtain the following analogue of the result for nilmanifolds
in \cite{ST24}.

\begin{thm}\label{threefold}
For a non-K\"ahler $C$-space $(M,J)$ of complex dimension three,
the following conditions are equivalent.
\begin{enumerate}
\item $M$ is geometrically Bott--Chern formal.
\item $M$ is ABC-geometrically formal.
\item $M$ admits a metric satisfying \eqref{GL}.
\item $M$ admits a pluriclosed metric.
\end{enumerate}
\end{thm}
\begin{proof}
By Theorem~\ref{main} it suffices to show that (iv) implies (i).
Since $M$ is non-K\"ahler, the fiber dimension $d$ is positive. Hence
the flag base $B$ has dimension at most two and admits a geometrically
formal K\"ahler metric. To see the latter assertion, it suffices to
consider a two-dimensional simple flag factor. Its Picard number is one,
since two omitted simple roots and the highest root would give at least
three distinct tangent root spaces. Its Hodge numbers are therefore
$h^{p,q}=\delta_{pq}$, and the powers of a K\"ahler form span the
harmonic space. In the product case one takes the product metric on
$\CP^1\times\CP^1$.

If $d=1$, the result follows from Corollary~\ref{elliptic}. If $d\geq2$,
then $\dim_\C B\leq1$ and $W_\pi\overline{W_\pi}=0$ automatically.
Theorem~\ref{bundle} concludes the proof.
\end{proof}

\subsection{Examples in higher dimension}

\begin{ex}\label{triple}
On $\SU(2)^3\times S^1$ we consider the product complex structure of
$M_{1,1}^{\ii}\times M_{0,1}^{\ii}$. By Corollary~\ref{ce}, both
factors admit pluriclosed metrics. The sum of their fundamental forms
is again pluriclosed. On the other hand, the semisimple rank is three.
Thus, for \emph{every} left-invariant complex structure on this group,
Proposition~\ref{ranklie} rules out a Hermitian metric satisfying
\eqref{GL} and Theorem~\ref{lie} rules out geometric Bott--Chern
formality.
\end{ex}

\begin{ex}\label{flagcounterexample}
The flag threefold $F=\SU(3)/T^2$ shows why the non-K\"ahler
assumption is needed in Theorem~\ref{threefold}. Every K\"ahler metric
on $F$ satisfies \eqref{GL}, whereas Example~\ref{flag3} excludes
geometric Bott--Chern formality.

For a non-K\"ahler example we consider $F\times S$, where $S$ is the Hopf
surface $M_{0,1}^{\ii}$. If $\omega_F$ is K\"ahler on $F$ and
$\omega_S$ is pluriclosed on $S$, then $\omega_F+\omega_S$ satisfies
\eqref{GL}, since $\ddb\omega_S=0$ and $\omega_S^2$ has top degree on
$S$. The projection onto
$F$ excludes geometric Bott--Chern formality by Corollary~\ref{flagimages}.
\end{ex}

\subsection*{Acknowledgements}
I am grateful to Jorge Lauret for his valuable suggestions. The idea
of studying geometric Bott--Chern formality on $C$-spaces grew out of
our conversations during my visit to C\'ordoba in 2025 and at the
workshop \emph{2 Days of Geometry in C\'ordoba} in October 2026.

This work was partially supported by GNSAGA of INdAM and by
grant~\#2026/05626-5, S\~ao Paulo Research Foundation (FAPESP).

\subsection*{Use of artificial intelligence}
The author was assisted by ChatGPT (OpenAI) in developing mathematical
arguments and drafting proofs and parts of the text. In particular,
ChatGPT proposed the approach to the classification of flag manifolds
in Section~\ref{sec:flags} using the Lefschetz lowering operator and
derivations of the cohomology algebra. ChatGPT and Claude (Anthropic)
were also used to check arguments, identify relevant references and
revise the manuscript. The author takes full responsibility for the
contents of this paper.

\linespread{0.95}

\end{document}